\documentclass[11pt]{amsart}
\usepackage[T1]{fontenc}
\usepackage[utf8]{inputenc}
\usepackage{amsmath,amssymb,amsthm,mathtools}
\usepackage{xcolor}
\usepackage{array,booktabs,microtype, float}
\usepackage[a4paper,margin=32mm]{geometry}
\usepackage[colorlinks=true,linkcolor=blue!55!black,
  citecolor=blue!55!black,urlcolor=blue!55!black]{hyperref}

\newtheorem{theorem}{Theorem}[section]
\newtheorem{definition}[theorem]{Definition}
\newtheorem{proposition}[theorem]{Proposition}
\newtheorem{lemma}[theorem]{Lemma}

\numberwithin{equation}{section}
\theoremstyle{definition}

\theoremstyle{remark}
\newtheorem{remark}[theorem]{Remark}

\newcommand{\C}{\mathbb C}
\newcommand{\PP}{\mathbb P}

\newcommand{\Lie}{\operatorname{Lie}}

\newcommand{\Aut}{\operatorname{Aut}}
\newcommand{\im}{\operatorname{im}}

\newcommand{\GL}{\operatorname{GL}}
\DeclareMathOperator{\PSO}{PSO}

\newcommand{\bP}{\mathbb{P}}

\newcommand{\h}{\mathfrak{h}}

\newcommand{\ev}{\operatorname{ev}}
\newcommand{\Ad}{\operatorname{Ad}}

\newcommand{\CO}{\operatorname{CO}}

\newcommand{\n}{\mathfrak{n}}
\newcommand{\f}{\mathfrak{f}}

\newcommand{\End}{\operatorname{End}}

\title[Equivariant compactification]
{Flag varieties as equivariant compactifications of opposite unipotent radicals}

\author{Cong Ding and Zhijun Luo}

\address{Cong Ding, School of Mathematical Sciences, Shenzhen University, 518060, Guangdong, China}
\email{\href{congding@szu.edu.cn }{congding@szu.edu.cn }}

\address{Zhijun Luo}
\email{\href{luozj@amss.ac.cn}{luozj@amss.ac.cn}}

\begin{document}
\begin{abstract}
  We treat all exceptional families in Cheong's uniqueness theorem for the equivariant structures of a flag variety $G/P$ serving as an equivariant compactification of the opposite unipotent radical $U^-\subset P^-$. By associating these equivariant structures with algebraic data given by some \textit{pre-Lie} products, we prove that, for these families, the inequivalent equivariant structures are infinitely many except for the cases where $G/P\cong \mathbb{P}^d, U^-\cong \mathbb{G}_a^d (d\leq 5)$. This also recovers the classical Hassett–Tschinkel correspondence for the additive structures on $\mathbb{P}^n$.
\end{abstract}
\maketitle

\section{Introduction}

Throughout this paper, we work over the complex number field $\mathbb{C}$. Let $N$ be a connected affine algebraic group. 
An \emph{equivariant compactification} of $N$ is a complete algebraic variety $X$ containing $N$ as a dense open subset such that the action of $N$ on itself by left translations extends to an algebraic action on the whole variety. Such an
algebraic action of $N$ on $X$ is called an equivariant \emph{$N$-structure}, or simply an \emph{$N$-structure} on $X$. Two $N$-structures $\rho_1$ and $\rho_2$ on $X$ are said to be \emph{equivalent}, if there exist $\varphi\in\Aut(N)$ and
$\psi\in \Aut(X)$ such that
$$
 \psi(\rho_1(n,x))=\rho_2(\varphi(n),\psi(x)),
$$
for all $n\in N,\ x\in X$.

Compactifications of reductive groups are usually studied by combinatorial methods. For example, fan theory comes in when we consider toric varieties. However, for unipotent algebraic groups, we lack a systematic theory to study their compactifications. The simplest unipotent example is the vector group $\mathbb G_a^n$. The classical work of Hassett and Tschinkel ~\cite{HassettTschinkel} related their equivariant compactifications by projective spaces to finite-dimensional local commutative algebras, which is the so-called \emph{Hassett-Tschinkel correspondence}. In particular, by their result, inequivalent $\mathbb{G}_a^n$-structures on $\mathbb{P}^n$ are infinitely many when $n\geq 6$.

In contrast to the case of projective space, Fu and Hwang
\cite[Theorem~1.2]{FuHwang} proved that an $n$-dimensional Fano manifold $X\not\simeq\mathbb{P}^n$ of Picard number one admits at most one $\mathbb G_a^n$-structure up to equivalence, provided that $X$ admits a family of minimal rational curves whose variety of minimal rational tangents (VMRT) at a general point is smooth. 
Extending the approach of Fu and Hwang, Cheong \cite[Theorem~1.1]{Cheong} proved that the compactification of the opposite unipotent radical $U^-\subset P^-$ by the associated flag variety $G/P$ is unique with only four exceptions: $(A_d,\alpha_1)$, $(C_{n+1}, \alpha_1)$, $(G_2,\alpha_1)$ and $(B_\ell, \alpha_\ell)$, where the simple roots determine the corresponding maximal parabolic subgroups. In particular, $(A_d,\alpha_1)$ is the Hassett-Tschinkel case. In a recent work of the authors \cite{DingLuo}, by passing to certain induced $\mathbb{G}_a^{2n}$-structures, we showed that $\bP^{2n+1} (n \geq 1)$ carries infinitely many inequivalent Heisenberg compactification structures, which is exactly the $(C_{n+1}, \alpha_1)$ case. For more literature on related topics, interested readers may also consult \cite{Arzhantsev, AZ, DFL, DKM, FHEuler, FuHwangContact} and the references therein.

These non-uniqueness phenomena motivate a unified description of the equivariant compactification structures in the four exceptional cases in Cheong's result.
In this paper, we study this question using pre-Lie algebras. We first recall the notion of a pre-Lie product, referring to \cite{Burde2006} for a survey.
\begin{definition}\label{intro:prelie}
Let $x\cdot y$ be a bilinear product on a vector space $W$ and write $L_x(y)=x\cdot y$. 
The product is called \textit{pre-Lie} if 
\begin{equation}\label{intro:prelieidentity}
[L_x,L_y]=L_{x\cdot y-y\cdot x}.
\end{equation}
Its commutator $[x,y]_\cdot=x\cdot y-y\cdot x$ is then a Lie bracket. 
\end{definition}
The pre-Lie algebra $(W,\cdot)$ is called \textit{nilpotent} if $L_x$ is nilpotent for every $x\in W$. For clarity, we also use $\mu$ to denote the product and $L^\mu_x,[,]_\mu$ to denote the corresponding left multiplication and commutator. Our main result is the following.
\begin{theorem}\label{mainthm}
    Let $X=G/P$ be a flag variety associated with $(A_d,\alpha_1)$, $(C_{n+1}, \alpha_1)$, $(G_2,\alpha_1)$ or $(B_\ell, \alpha_\ell)$, where $d,n\geq 1,\ell\geq 3$ and $\alpha_1$ is the short simple root in the $G_2$ case. Let $U^-$ be the unipotent radical of the opposite parabolic subgroup $P^-$. Then there are infinitely many inequivalent $U^-$-structures on $X$ except when $X\cong \mathbb{P}^d, U^-\cong \mathbb{G}^d_a (d\leq 5)$.
\end{theorem}

In Section \ref{sec:generalizedHT}, 
We interpret the algebraic actions on the open orbit in terms
of simply transitive affine representations. At the Lie algebra
level, the images of their differentials can be realized as
graphs of linear maps, and the condition that these graphs
be closed under the Lie bracket is precisely the pre-Lie identity.
A similar graph equation has also been used in \cite{DFL} in the study of Heisenberg group actions on cominuscule varieties.
Then these equivariant structures can be associated with the algebraic data given by the pre-Lie products, and the correspondences will be made explicitly in Section \ref{sec:infi}. We call them the generalized Hassett–Tschinkel correspondences, since in Type A case, it recovers the classical Hassett–Tschinkel correspondence for the $\mathbb{G}^d_a$-structures on $\mathbb{P}^d$. Also in Section \ref{sec:infi}, we construct the pre-Lie products explicitly and finish the proof of the infinitude.

Throughout this paper, we consider equivariant compactifications of $N=U^-$ on $X=G/P$ without assuming $G$ to be the full automorphism group of $X$. In particular, the $G_2$ case is studied inside $\Aut(Q^5)=\PSO_7$, and the $B_\ell$ case inside the automorphism group of the spinor variety $S_{\ell+1}$.

\medskip
{\em Acknowledgments: C. Ding was partially supported by the National Natural Science Foundation of China (Grant No. 12601146) and the Shenzhen Peacock Plan. }

{\em AI disclosure: During the preparation of this manuscript, the authors used ChatGPT Astra to assist with language editing, literature searches, and the development and refinement of several mathematical arguments. The authors independently verified and substantially simplified the mathematical arguments developed by AI, revised the manuscript as necessary, and take full responsibility for its mathematical content.
}

\section{The generalized Hassett–Tschinkel correspondences}\label{sec:generalizedHT}
Let $\Gamma \subset \GL(W)$ be an algebraic subgroup. The semidirect product on $W\rtimes\Gamma$ is given by the affine transformations, i.e., for $w,w'\in W,g,g'\in \Gamma$ $(w,g)(w',g')=(w+gw',gg')$. Accordingly, its Lie bracket is given by 
\begin{equation}
    [(x,A),(y,B)]=(Ay-Bx,[A,B]).
\end{equation}
$W\rtimes \Gamma$ has a standard embedding into $\GL(\mathbb{C}\oplus W)$ by $(w,g)\rightarrow \begin{pmatrix}
    1 & 0\\
    w&g
\end{pmatrix}$. For the Lie algebra, the corresponding embedding is given by $(x, A)\rightarrow \begin{pmatrix}
    0 & 0\\
    x&A
\end{pmatrix}$.
Let $N$ be a unipotent algebraic group of dimension $\dim(W)$, with Lie algebra $\mathfrak{n}$. For a free and transitive affine action of $N$ on $W$ whose linear part lies in $\Gamma$, we have the affine representation
\[\rho=(b,\mathcal D): N \rightarrow W\rtimes\Gamma, \] where $b$ is the orbit map $b: N\rightarrow W$ with $b(n)=n.0$, and $\mathcal D(n)$ is the differential of the action at $0$.
$\Gamma$ has a natural action on a pre-Lie product $\mu$. For $\gamma\in \Gamma$, \[\gamma\cdot \mu(x,y)=\gamma(\mu(\gamma^{-1}x,\gamma^{-1}y)).\] Let $\mu'=\gamma\cdot \mu$, then $L^{\mu'}_x=\gamma L^\mu_{\gamma^{-1}x}\gamma^{-1}$ and $(W,\mu)\rightarrow (W,\mu')$ is a pre-Lie algebra isomorphism.
\begin{proposition}\label{prop:pre-Lie-corresp}
    The affine representations given by the free and transitive affine actions with image in
$W\rtimes\Gamma$, modulo conjugacy in $W\rtimes\Gamma$ and automorphisms of $N$, are in one-to-one correspondence with the pre-Lie products $\mu$ on $W$ satisfying
    \begin{enumerate}
        \item $(W,\mu)$ is nilpotent,
        \item $L^\mu_x\in \Lie(\Gamma)$, 
        \item $(W,[,]_\mu)\cong \mathfrak{n}$,
    \end{enumerate}
    modulo the action of $\Gamma$.
\end{proposition}
\begin{proof}
Let $\rho$ be the affine representation. The evaluation map $\ev=db_e: \mathfrak{n}\rightarrow W$ is surjective by transitivity and $d\rho\circ \ev^{-1}$ can be written as the graph
\[d\rho\circ \ev^{-1}(x)=(x,f(x)),\] where $f:W\rightarrow \Lie(\Gamma)$ is linear. Let $\mu(x,y)=f(x).y$. Note that 
\[
[(x,f(x)),(y,f(y))]=(f(x).y-f(y).x,[f(x),f(y)])\in \im(d\rho),
\]
we know $\mu$ is a pre-Lie product and $L^\mu_x=f(x)\in \Lie(\Gamma)$. 
Also, $[x,y]_\mu=f(x).y-f(y).x$ and $(W,[,]_\mu)\cong \mathfrak{n}$. 
Moreover, since $N$ is unipotent, for any $n\in N$, $\mathcal D(n)$ is a unipotent transformation. Then $L^\mu_x=f(x)$ is nilpotent, as $f=d_e\mathcal D \circ \ev^{-1}$.

Conversely, given a pre-Lie product $\mu$ on $W$ satisfying (1)-(3), choose a Lie algebra isomorphism $\varphi:\mathfrak n\to(W,[,]_\mu)$. 
Let $\widetilde\rho(x)=(\varphi(x),L^\mu_{\varphi(x)}):
\mathfrak n\rightarrow W\rtimes\operatorname{Lie}(\Gamma)$. 
$\widetilde{\rho}$ is a Lie algebra homomorphism by the pre-Lie identity $[L^\mu_x,L^\mu_y]=L_{[x,y]_\mu}$. 
To write down the affine action explicitly, we use the standard embedding of $W\rtimes \Lie(\Gamma)$ into $\mathfrak{gl}(\mathbb{C}\oplus W)$ so that 
\[
\widetilde{\rho}(x)=\begin{pmatrix}
    0 & 0\\
    \varphi(x) & L_{\varphi(x)}
\end{pmatrix}.
\] 
Then \[\rho(\exp(x))=\exp \widetilde{\rho}(x)=\begin{pmatrix}
    1 & 0\\
    \sum_{k\geq 0}\dfrac{L^k_{\varphi(x)}\varphi(x)}{(k+1)!} & \exp(L_{\varphi(x)})
\end{pmatrix},\]
and the resulting affine action is 
\[
\exp(x).w= \exp(L_{\varphi(x)}).w+\sum_{k\geq 0}\dfrac{L^k_{\varphi(x)}\varphi(x)}{(k+1)!}. 
\]
The action is algebraic since $L_{\varphi(x)}$ is nilpotent. The orbit map at the origin is  $\exp(x)\rightarrow \sum_{k\geq 0}\dfrac{L^k_{\varphi(x)}\varphi(x)}{(k+1)!}$, whose differential at the identity is precisely $\varphi$. 
Thus, the orbit is open. By the Kostant-Rosenlicht theorem \cite[Theorem~17.64]{Milne}, the orbit is also closed, and hence it is all of $W$. The stabilizer is finite and therefore trivial, as $N$ is unipotent.

It remains to verify that the correspondence respects the equivalence relations. 
Let $H_1, H_2 \subset W\rtimes \Gamma$ be images of $N$ under two homomorphisms defined by two affine representations. Suppose that they correspond to pre-Lie products $\mu_1,\mu_2$ and $H_2=gH_1g^{-1}$ for some $g\in W\rtimes \Gamma$. By the transitivity of $H_2$, we may assume that $g=(0, \gamma)$ for some $\gamma\in \Gamma$. 
Note that on Lie algebras, \[\Ad(0,\gamma).(y,L^{\mu_1}_y)=(\gamma y,\gamma L^{\mu_1}_y\gamma^{-1}).\] 
Then $L^{\mu_2}_{\gamma y}=\gamma L_y^{\mu_1}\gamma^{-1}$ and $\mu_2(\gamma y,\gamma z)=\gamma(\mu_1(y,z))$ for any $y,z\in W$. Hence $\mu_2=\gamma \cdot \mu_1$. Conversely, if $\mu_2=\gamma\cdot\mu_1$, the same computation
and exponentiation give $H_2=(0,\gamma)H_1(0,\gamma)^{-1}$.
Since both affine actions are free, this conjugation induces
an automorphism of $N$.
\end{proof}

Let $\mathcal{O}\subset X$ be the open orbit of the action of $N$. Next, we prove that such an action of $N$ on $X$ with an open orbit is $\Aut^0(X)$-conjugate to an action whose open orbit is the big Schubert cell in $X$, and then give the stabilizer subgroup of $\mathcal{O}$ under $\Aut(X)$. These stabilizer subgroups actually give affine actions in Proposition \ref{prop:pre-Lie-corresp}.


\begin{lemma}\label{lem:schubert-stabilizer}
Let $X$ be a complex rational homogeneous variety of Picard number one.
Suppose that $\widetilde{G}=\Aut^0(X)$ is simple and that
$X=\widetilde G/\widetilde{P}$ with $\widetilde P$ cominuscule.
Let $\widetilde{P}^-$ be an opposite parabolic subgroup. Write $\widetilde{U}^-=R_u(\widetilde{P}^-)$, $W = \Lie(\widetilde{U}^-),o=e\widetilde{P}$ and $ \Omega= \widetilde{U}^-\cdot o$. The differential at zero of $w \rightarrow \exp(w)\cdot o$ identifies $W$ with $T_oX$. 
Let $K=\operatorname{Stab}_{\Aut(X)}(\Omega)$ and let $K_o$ be the
stabilizer of $o$ in $K$. Then
\[
  K\simeq W\rtimes\Gamma,
\]
where $\Gamma=\{d_o f\mid f\in K_o\}\subseteq\GL(W)$. The connected component $K^0=\widetilde{P}^-$.
Moreover, every algebraic action of a connected unipotent algebraic group on $X$
with an open orbit is conjugate under $\widetilde G$ to an action
whose open orbit is $\Omega$.
\end{lemma}

\begin{proof}
Choose a Borel subgroup $B^-\subseteq\widetilde P^-$ containing a
maximal torus of $\widetilde P\cap\widetilde P^-$. The boundary
$D=X\setminus\Omega$ is the unique $B^-$-stable Schubert divisor.
Since $\Omega=\widetilde P^-\cdot o$, we have
\[
  \widetilde P^-\subseteq
  \operatorname{Stab}_{\widetilde G}(D)
  =K\cap\widetilde G\subsetneq\widetilde G.
\]
As $\widetilde P^-$ is a maximal parabolic subgroup, equality holds
in the first inclusion. Since $K^0\subset \widetilde G$, thus $K^0=\widetilde P^-$.

Since $\widetilde{U}^-$ acts freely and transitively on $\Omega$, every element of $K$ admits a unique decomposition $uk$, with $u\in \widetilde{U}^-$ and $k\in K_o$. Together with the normality of $\widetilde{U}^-$ in $K$, this yields $K=\widetilde{U}^-\rtimes K_o$. Since $\widetilde P^-$ is cominuscule, $\Lie(\widetilde{U}^-)$ is abelian. For $f\in K_o$ and $w\in W$ we have
\[
  f(\exp(w)\cdot o)
  =\exp\bigl(\operatorname{Ad}(f)w\bigr)\cdot o=\exp((d_of)w)\cdot o.
\]
Thus $f$ acts linearly on $W$. This representation of $K_o$ is
faithful because $\Omega$ is dense in $X$. It follows that the restriction
identifies $K$ with $W\rtimes\Gamma$. In particular, $\Gamma^0$ is
the image of the Levi subgroup $\widetilde P\cap\widetilde P^-$ on $W$.

Finally, let $H\subseteq\widetilde G$ be the image of a connected
unipotent algebraic group acting on $X$ with an open orbit. Since $H$ is
contained in a Borel subgroup, we may conjugate $H$ into
$B^-\subseteq\widetilde P^-$. The open $H$-orbit meets the
$H$-stable set $\Omega$ and hence lies in $\Omega$. By the
Kostant--Rosenlicht theorem \cite[Theorem~17.64]{Milne}, this open orbit is also Zariski closed in $\Omega$. Thus, the orbit equals $\Omega$.
\end{proof}

For a symmetric bilinear form $q$, let $\CO(W,q)=\{S\in\GL(W):S^*q=cq\text{ for some }c\in\C^*\}$. We have
\begin{proposition}\label{prop:linear-isotropy}
In the notation of Lemma~\ref{lem:schubert-stabilizer},
identify $W=\Lie(U^-)$ with $T_oX$. For the four homogeneous spaces under
consideration, $\Gamma$ is given by
\[
\begin{array}{c|c|c|c}
G/P & X & W & \Gamma \\ \hline
A_d/P_1 & \PP^d & \C^d & \GL_d \\
C_{n+1}/P_1 & \PP^{2n+1} & \C^{2n+1} & \GL_{2n+1} \\
G_2/P_1 & Q^5 & \C^5 & \CO(W,q) \\
B_\ell/P_\ell & \mathbb S_m & \Lambda^2 E & \Gamma_E
\end{array}
\]
Here $q$ is a nondegenerate quadratic form on $\C^5$,
$m=\ell+1\geq4$, $E=\C^m$, and
\[
\Gamma_E=
\begin{cases}
 \{\Lambda^2 A\mid A\in\GL(E)\}, & m\geq5,\\
 \CO_6, & m=4.
\end{cases}
\]

\end{proposition}

\begin{proof}
By Lemma~\ref{lem:schubert-stabilizer}, the identity component $\Gamma^0$ is identified with the Levi factor $\widetilde P\cap\widetilde P^-$ of $\widetilde P^-$ via its adjoint action on $W$.
The description of $\Gamma^0$ follows from the standard description of the isotropy representations of cominuscule homogeneous varieties, see for example \cite[Sections~4.1--4.3 and~4.5]{PS}.
By \cite[Proposition~1]{Demazure}, the automorphism group $\Aut(X)$ is connected in all the cases under consideration except when $X=\mathbb S_4\simeq Q^6$.
In this exceptional case, the full linear isotropy group is $\CO_6$, whose identity component is $\mathrm{GSO}_6=\Lambda^2\GL_4$.
\end{proof}

\section{Infinitude of the equivariant structures}\label{sec:infi}
In this section, we will prove Theorem \ref{mainthm} through a case-by-case study. For Type $A$ and Type $C$ cases, we give a new proof of the infinitude different from \cite{HassettTschinkel} and \cite{DingLuo}, so that the four cases can be treated in a uniform manner using explicit one-parameter families of pre-Lie products and intrinsic algebraic invariants.

For Type $G_2$ and Type $B$ cases, we use $\mathfrak f_{\ell,k}$ to denote the free nilpotent Lie algebra of step $k$ on $\ell$ generators, where $\ell$ is the number of free generators and $k(k\geq 2)$ is the nilpotency class.
\subsection{Type $A$ case}
First, we recover the classical Hassett--Tschinkel correspondence.
\begin{proposition}[Hassett--Tschinkel {\cite{HassettTschinkel}}]
    Equivalence classes of $\mathbb G_a^d$-structures on $\PP^d$
are in one-to-one correspondence with isomorphism classes
of $(d+1)$-dimensional local commutative associative unital
algebras.
\end{proposition}

\begin{proof}
Let $W=\C^d$. By Lemma~\ref{lem:schubert-stabilizer}
and Proposition~\ref{prop:linear-isotropy}, we may assume
that the open orbit is the standard affine chart $W$,
whose stabilizer is $W\rtimes\GL(W)$. Since $\mathbb G_a^d$ is abelian, it follows from
Proposition~\ref{prop:pre-Lie-corresp} that the equivalence classes
of the $\mathbb G_a^d$-structures on $\mathbb P^d$ correspond
bijectively to the isomorphism classes of the commutative pre-Lie
products on $W$ with nilpotent left multiplications.

By commutativity, the pre-Lie identity reduces to
$
[L_x,L_y]=0,
$ for any $x,y\in W$.
It follows that
\[
(x\cdot y)\cdot z
=z\cdot(x\cdot y)
=x\cdot(z\cdot y)
=x\cdot(y\cdot z),
\]
hence, such a pre-Lie product is associative.
Moreover, every element $x\in W$ is nilpotent, since
$x^{d+1}=L_x^d x=0$. After unitization, we obtain a commutative
associative algebra $R=\C 1\oplus W$ of dimension $d+1$.
Since every element of $W$ is nilpotent, $R$ is local.

Conversely, let $R$ be a $(d+1)$-dimensional local
commutative associative unital algebra.
Then one can easily check that the multiplication on its maximal ideal $\mathfrak m$ defines a commutative pre-Lie product with nilpotent left multiplications.
This completes the proof.
\end{proof}

Let $W=\C^d$. For $d\geq6$, choose a basis
$e_1,\ldots,e_{d-2},u,v$ of $W$ and let $Z=\operatorname{Span}_{\mathbb{C}}\{ u,v\}$.
For $t\in\C\setminus\{0,1\}$, define a bilinear product $\mu_t$
on $W$ by
\begin{equation}\label{eq:Aproduct}
 \mu_t(e_1,e_1)=u,\quad \mu_t(e_2,e_2)=v,\qquad
 \mu_t(e_3,e_3)=u+v,\quad \mu_t(e_4,e_4)=u+tv,
\end{equation}
and all other products of the basis vectors vanish. 
Since all products lie in $Z$ and $Z$ annihilates $W$, every triple product vanishes. 
Thus $\mu_t$ is commutative and associative, hence pre-Lie, and $(L_x^{\mu_t})^2=0$ for every $x\in W$.

\begin{lemma}\label{lem:Aparameter}
The products $\mu_t$ and $\mu_s$ are isomorphic if and only if
the unordered sets $\{0,\infty,1,t\}$ and $\{0,\infty,1,s\}$
are projectively equivalent in $\PP^1$.
\end{lemma}

\begin{proof}
For $x=\sum_i a_i e_i+z$ with $z\in Z$, we have
$$
 \operatorname{Im}L_x^{\mu_t}
 =\operatorname{Span}_{\mathbb{C}}\{a_1u,a_2v,a_3(u+v),a_4(u+tv)\}.
$$
Since $t\ne0,1$, as $x$ varies in $W$, the possible
one-dimensional images of $L_x^{\mu_t}$ are precisely
$
 \C u,\C v,\C(u+v),\C(u+tv).
$
Under a suitable identification of $\PP(Z)$ with $\PP^1$,
these four lines correspond to the points $0,\infty,1,t$,
respectively. Since for any pre-Lie product isomorphism $F:(W,\mu_t)\to(W,\mu_s)$, we have
\[
F(L_x^{\mu_t}y)
=F(\mu_t(x,y))
=\mu_s(Fx,Fy)
=L_{Fx}^{\mu_s}(Fy),
\]
for all $x,y\in W$, it carries the four lines for $t$ onto those for $s$. Conversely, lift a projective equivalence to $S\in\GL(Z)$.
Writing $z_i(t)=\mu_t(e_i,e_i)$ for $1\leq i\leq4$, we have
$$
 Sz_i(t)=c_i z_{\sigma(i)}(s)
$$
for some permutation $\sigma$ of $\{1,2,3,4\}$ and scalars
$c_i\in\C^*$. Extend $S$ to $W$ by sending $e_i$ to
$\sqrt{c_i}\,e_{\sigma(i)}$ for $i\leq4$ and fixing the
remaining $e_i$. By \eqref{eq:Aproduct}, this gives an
isomorphism from $(W,\mu_t)$ to $(W,\mu_s)$.
\end{proof}

\begin{proposition}\label{prop:Ainfinity}
For $d\geq6$, let $\rho_t$ be the $\mathbb{G}^d_a$-structure associated with
$\mu_t$. Then, for $s,t\in\C\setminus\{0,1\}$, we have
$
 \rho_s\simeq\rho_t$
if and only if $ s\in\left\{t,\frac1t,1-t,\frac1{1-t},
             \frac{t}{t-1},\frac{t-1}{t}\right\}$.
Moreover, $\PP^d$ admits infinitely many pairwise
inequivalent $\mathbb G_a^d$-structures for every $d\geq6$.
\end{proposition}

\begin{proof}
For $d\geq6$, Lemma~\ref{lem:Aparameter} reduces the equivalence
of $\rho_s$ and $\rho_t$ to the projective equivalence of two
unordered quadruples. Recall that the cross-ratio of four distinct ordered points $a,b,c,d\in\mathbb P^1$ is defined by
\[
[a,b;c,d]=\frac{(c-a)(d-b)}{(c-b)(d-a)},
\] which is invariant under projective transformations. Note that
$[\infty,0;1,t]=t.
$
The possible cross-ratios of the set
$\{0,\infty,1,t\}$ are precisely the six values listed in the
statement. This proves the assertion. Then, for $t>2$, only $t$ in this set exceeds $2$.
Hence distinct parameters $t>2$ give pairwise
inequivalent $G_a^d$-structures.
\end{proof}
\begin{remark}
    For every $d\geq6$, the four points of our family are the branch points of the double cover defined by $y^2=x(x-1)(x- t)$, making explicit the
connection with elliptic curves observed by Hassett
and Tschinkel \cite[Section~3]{HassettTschinkel} for $d=6$.
\end{remark}
\subsection{Type $C$ case}
Let $P=P_1$ be the maximal parabolic subgroup of $C_{n+1}$ corresponding to the short simple root $\alpha_1$, and let $N=R_u(P^-)$.
We know $X\simeq \mathbb P^{2n+1}$, $N$ is isomorphic to the complex Heisenberg group $\mathbb{H}_{2n+1}$ and $\n=\Lie(N)\simeq\h_{2n+1}$. 
\begin{proposition}\label{prop:heisinvariant}
Let $n\geq 1$ and $\mathbb H_{2n+1}$ be the complex Heisenberg group with Lie algebra $\h_{2n+1}$. 
Equivalence classes of $\mathbb H_{2n+1}$-structures on $\PP^{2n+1}$ are in one-to-one correspondence with isomorphism classes of pre-Lie products $\mu$ on $\h_{2n+1}$ satisfying
$$
[x,y]_\mu:= \mu(x, y)-\mu(y, x)=[x,y]
$$
(i.e., its commutator equals the given Heisenberg bracket) and $ L_x$ is nilpotent for every $x\in\h_{2n+1}$. 
Moreover, there are infinitely many inequivalent such structures for every $n\geq 1$.
\end{proposition}

\begin{proof}
By Lemma~\ref{lem:schubert-stabilizer},
we may take the open orbit to be the standard affine chart $W\simeq\C^{2n+1}$. 
In this case, $\Gamma=\GL(W)$ by Proposition~\ref{prop:linear-isotropy}. The correspondence is straightforward from Proposition \ref{prop:pre-Lie-corresp}.

To prove infinitude, choose a basis $e_1,\ldots,e_n,f_1,\ldots,f_n,z$ of $\h_{2n+1}$ such that $[e_i,f_j]=\delta_{ij}z$ and all other brackets vanish. 
For $t\in\C$, define
\begin{equation}\label{eq:heisprod}
 \mu_t(e_i, f_j)=\bigl(\tfrac12+t\bigr)\delta_{ij}z,
 \qquad
 \mu_t(f_j, e_i)=\bigl(t-\tfrac12\bigr)\delta_{ij}z,
\end{equation}
and $\mu_t$ is zero for all other ordered pairs of basis vectors.
The commutator induced by $\mu_t$ is the given Heisenberg bracket. 
Since all products lie in $\C z$ and $z$ annihilates $\h_{2n+1}$, every triple product vanishes. 
Thus $\mu_t$ is associative, hence pre-Lie, and $(L^{\mu_t}_x)^2=0$ for every $x\in\h_{2n+1}$.

We claim that $\mu_t$ and $\mu_s$ are isomorphic if and only if $s=\pm t$.
Indeed, let $\lambda$ be a scalar for which there exists a noncentral element $x\in \mathfrak{h}_{2n+1}$ satisfying
$$
 \mu_t(x, y)=\lambda[x,y],
$$
for all $y\in\h_{2n+1}$. 
This condition is invariant under pre-Lie algebra isomorphisms preserving the prescribed Heisenberg bracket.
Writing $x=\sum_i(a_i e_i+b_i f_i)+cz$ and taking $y=f_j$ and
$y=e_j$ respectively, we obtain
$$
 \bigl(\tfrac12+t-\lambda\bigr)a_j=0,\qquad
 \bigl(\tfrac12-t-\lambda\bigr)b_j=0
 \qquad (1\leq j\leq n).
$$
Note that $x$ is noncentral, at least one $a_j$ or $b_j$ is nonzero. 
Thus $\lambda=\frac{1}{2}\pm t$ and the corresponding $x$ can be chosen to be $e_1$ and $f_1$ respectively. 
Conversely, exchanging $e_i$ and $f_i$ for every $i$ and sending $z$ to $-z$ gives an isomorphism from $\mu_t$ to $\mu_{-t}$. 
The claim follows. 
Therefore, distinct $t\in \mathbb{R}_{>0}$ give inequivalent $\mathbb H_{2n+1}$-structures.
\end{proof}
\subsection{Type $G_2$ case}
Let $P=P_1$ be the maximal parabolic subgroup of $G_2$ corresponding
to the short simple root, and let $N=R_u(P^-)$.
We know $G_2/P_1\simeq Q^5$ and $\n=\Lie(N)\simeq\f_{2,3}$. In this case, $\Gamma= \CO(W,q)$.
Choose a basis $x,y,z,u,v$ of $\n$ in which the only nonzero
brackets, up to skew-symmetry, are
\begin{equation}\label{eq:g2bracket}
 [x,y]=z,\qquad [x,z]=u,\qquad [y,z]=v.
\end{equation}
If we write $\n=\mathfrak{n}_{-1}\oplus \n_{-2}\oplus n_{-3}$ as a graded Lie algebra, then $\n_{-1}=\operatorname{Span}_{\mathbb{C}}\{x,y\},\n_{-2}=\C z,n_{-3}=\operatorname{Span}_{\mathbb{C}}\{u,v\}$.

The following lemma is straightforward, from Proposition \ref{prop:pre-Lie-corresp}, Lemma 
\ref{lem:schubert-stabilizer}, and Proposition \ref{prop:linear-isotropy}.
\begin{lemma}\label{lem:g2correspondence}
Equivalence classes of $N$-structures on $Q^5$ are in one-to-one
correspondence with equivalence classes of pairs $(\mu,q)$, where
$\mu$ is a pre-Lie product on $\n$ and $q$ is a nondegenerate
symmetric bilinear form on $\n$, and for all $X,Y,Z\in\n$,
\begin{enumerate}
\item $L_X^\mu$ is nilpotent,
\item $L^\mu_X\in \Lie(\Gamma)$, i.e., $q(L_X^\mu Y,Z)+q(Y,L_X^\mu Z)=0$.
\item $[X,Y]_\mu:=\mu(X,Y)-\mu(Y,X)=[X,Y]$.
\end{enumerate}
Two pairs $(\mu,q)$ and $(\mu',q')$ are said to be equivalent if there exist
$F\in\Aut(\n)$ and a nonzero scalar $c$ such that
$$
 F\mu(X,Y)=\mu'(FX,FY)\quad\text{for all }X,Y\in\n,
 \qquad F^*q'=cq.
$$
\end{lemma}

For $t\in \C\setminus\{\pm\tfrac12,\pm\tfrac32\}$, let
$
 a=\tfrac12+t,b=\tfrac12-t,
 p=\frac{1}{1+b}, r=\frac{1}{1+a}
$.
To construct such pairs $(\mu, q)$, we first split the bracket $[x,y]=z$
into two products, namely, let \begin{equation}\label{eq:g2product1}
    \mu_t(x,y)=az, \quad  \mu_t(y,x)=-bz.
\end{equation} 
Then it is easy to check that the pre-Lie identity determines the
coefficients as follows:
\begin{equation}\label{eq:g2product2}
\begin{aligned}
 \mu_t(x,z)&=pu, &  \mu_t(z,x)&=(p-1)u,\\
 \mu_t(y,z)&=rv, & \mu_t(z,y)&=(r-1)v.
\end{aligned}
\end{equation}
Then we take $\mu_t$ that satisfies $\eqref{eq:g2product1},\eqref{eq:g2product2}$ and all other products of basis vectors equal to zero.
Let $q_t$ be the non-degenerate symmetric bilinear form whose only nonzero pairings, up to symmetry, are
\begin{equation}\label{eq:g2metric}
 q_t(x,v)=b(1+a),\qquad
 q_t(y,u)=-a(1+b),\qquad
 q_t(z,z)=1.
\end{equation}

\begin{lemma}\label{lem:g2valid}
For every $t\in \C\setminus\{\pm\tfrac12,\pm\tfrac32\}$, the pair $(\mu_t,q_t)$ satisfies the
conditions of Lemma~\ref{lem:g2correspondence}.
\end{lemma}

\begin{proof}
For simplicity, we write $L_X=L_X^{\mu_t}$ for every
$X\in\mathfrak n$. To verify the pre-Lie identity, it suffices to show that
$[L_x,L_y]=L_z$, since $L_u=L_v=0$ and $L_z$ commutes with
every left multiplication. Both sides vanish on $z,u,v$.
On $x$ and $y$, the identity reduces to
$
 -bp=p-1, -ar=r-1
$ respectively.
For nilpotence, it is easy to check from the definition that $L_X^3=0$ for all $X\in\n$.
To check that $L_x, L_y\in \Lie(\Gamma)$,  the only identities
with nonzero terms, up to symmetry, are
$$
\begin{aligned}
 q_t(L_xy,z)+q_t(y,L_xz)&=a-pa(1+b)=0,\\
 q_t(L_yx,z)+q_t(x,L_yz)&=-b+rb(1+a)=0.
\end{aligned}
$$
Their commutator $L_z$ is in $\Lie(\Gamma)$ as well, then (2) is satisfied as $L_u=L_v=0$. (3) is straightforward from the definition.
\end{proof}

\begin{proposition}\label{prop:g2invariant}
For each $t\in \C\setminus\{\pm\tfrac12,\pm\tfrac32\}$, let $\rho_t$ represent the equivalence class
of $N$-structures on $Q^5$ associated with $(\mu_t,q_t)$ by
Lemmas~\ref{lem:g2correspondence} and~\ref{lem:g2valid}.
For $s,t\in  \C\setminus\{\pm\tfrac12,\pm\tfrac32\}$, 
$
 \rho_s\simeq\rho_t$ if and only if $s=\pm t.
$
Moreover, $Q^5$ admits infinitely many 
inequivalent $N$-structures.
\end{proposition}

\begin{proof}
We show that the product alone determines $t$ up to sign.
Let 
$
 D=[\n,\n]=\operatorname{Span}_{\mathbb{C}}\{z,u,v\} $, $
 Z=Z(\n)=\operatorname{Span}_{\mathbb{C}}\{ u,v\}$ be the center of $\n$ and $V=\n/D$.
For all $X,Y\in\n$, $[X,Y]\in D,\mu_t(X, Y)\in D$. 
Moreover, if at least one of $X$ and $Y$ belongs to $D$, then $[X,Y]\in Z,\mu_t(X, Y)\in Z$. 
They therefore induce bilinear maps $V\times V\to D/Z$, denoted by $\omega$ and $B_t$, respectively. 
Since $\omega(\bar x,\bar y)=z+Z$ spans the one-dimensional space $D/Z$,
the alternating form $\omega$ on the two-dimensional space $V$ is nondegenerate. 
Hence there is a unique $K_t\in\End(V)$ such that
\begin{equation}\label{eq:g2K}
 B_t(\xi,\eta)=\omega(K_t\xi,\eta)
 \qquad(\xi,\eta\in V).
\end{equation}

Any isomorphism from $\mu_t$ to $\mu_s$ preserves the Lie bracket and hence carries $D$ and $Z$ onto themselves. 
Denote the induced maps on $V$ and $D/Z$ by $A$ and $C$, respectively.
Then we have
$$
 \omega(K_s A\xi,A\eta)
 =B_s(A\xi,A\eta)=C B_t(\xi,\eta)=\omega(AK_t\xi,A\eta).
$$
The nondegeneracy of $\omega$ gives $K_s A=AK_t$. 
Also, from \eqref{eq:g2product1}, for every $\eta\in V$ we have
$$
 B_t(\bar x,\eta)=a\omega(\bar x,\eta),\qquad
 B_t(\bar y,\eta)=b\omega(\bar y,\eta).
$$
The nondegeneracy of $\omega$ therefore implies that $K_t\bar x=a\bar x$ and $K_t\bar y=b\bar y$.
Hence, with respect to the basis $\bar x,\bar y$, we have
$$
 K_t=
 \begin{pmatrix}
 \tfrac12+t&0\\
 0&\tfrac12-t
 \end{pmatrix}.
$$
It follows that $\rho_s\simeq\rho_t$ implies
$
 \tfrac14-s^2=\det K_s=\det K_t=\tfrac14-t^2,
$ so $s=\pm t$.

Conversely, replacing $t$ by $-t$ interchanges $a,b$ and $p,r$.
It follows from \eqref{eq:g2product1},\eqref{eq:g2product2} and \eqref{eq:g2metric}
that the linear map $F$ given by
$$
 (x,y,z,u,v)\longmapsto(y,x,-z,-v,-u)
$$
satisfies
$
 F(\mu_t(X, Y))=\mu_{-t}(F(X),F(Y)),
 $ and $ F^*q_{-t}=q_t.
$
Hence, $\rho_t\simeq\rho_{-t}$ from Lemma~\ref{lem:g2correspondence}. 
Different parameters $0<t<\tfrac12$ now give inequivalent $N$-structures.
\end{proof}

\subsection{Type $B$ case}
Let $\ell\geq3$, $P=P_\ell$ be the maximal parabolic subgroup of $B_\ell$ corresponding to the short simple root. $X=B_\ell/P_\ell\simeq\mathbb S_{\ell+1}$,
and $N=R_u(P^-)$. Write $E=\C e_0\oplus V$, where
$\dim V=\ell$, and identify
$$
 W=\Lambda^2 E\simeq V\oplus\Lambda^2 V
$$ via
 $e_0\wedge v+\zeta\longleftrightarrow v+\zeta
$.
Recall that $\Lie(N)\simeq\f_{\ell,2}$ is the free two-step
nilpotent Lie algebra on $V$, with an underlying vector space
$V\oplus\Lambda^2 V$ and bracket
$$
 [v+\zeta,w+\eta]=v\wedge w.
$$

Also, from Proposition \ref{prop:pre-Lie-corresp}, Lemma 
\ref{lem:schubert-stabilizer}, and Proposition \ref{prop:linear-isotropy}, we have
\begin{lemma}\label{lem:Bcorrespondence}
Equivalence classes of $N$-structures on $X$ are in one-to-one
correspondence with $\Gamma_E$-orbits of pre-Lie products $\mu$
on $W$ satisfying
\begin{enumerate}
\item $(W,[\, ,\,]_\mu)\simeq\f_{\ell,2}$,
\item $L_x^\mu$ is a nilpotent element of $\Lie(\Gamma_E)$
for every $x\in W$.
\end{enumerate}
\end{lemma}

Take a subspace $A\subset V$ of codimension one and write $V=A\oplus\C b$. For $t\in\C$, define $T_t\in\End(V)$ by
$
 T_t|_A=I_A,T_t b=tb.
$
Consider the bilinear product on $W$ given by
\begin{equation}\label{eq:Bprod}
 \mu_t(v+\zeta, w+\eta)=T_t v\wedge w.
\end{equation}

\begin{lemma}\label{lem:Bvalid}
The product $\mu_t$ satisfies the conditions of
Lemma~\ref{lem:Bcorrespondence} if and only if $t\ne-1$.
\end{lemma}

\begin{proof}
From the definition, every triple product vanishes.
In particular, $\mu_t$ is associative and satisfies the pre-Lie identity. Hence, it is pre-Lie, and $L_x^2=0$ for every $x\in W$. 
To show that $L_x\in\Lie(\Gamma_E)$, for $x=v+\zeta$, 
let $g_s\in\GL(E)$ fix $V$ pointwise and send $e_0$ to $e_0+sT_t v$. Then for $w\in V,\eta\in \Lambda^2 V$
$$
 (\Lambda^2 g_s)(e_0\wedge w+\eta)
 =e_0\wedge w+\eta+sT_t v\wedge w.
$$
Thus $I+sL_x=\Lambda^2 g_s\in\Gamma_E$ (including the case $\ell=3$).
Differentiating at $s=0$ gives $L_x\in\Lie(\Gamma_E)$. 
The commutator of $\mu_t$ is given by
$$
 [v,w]_{\mu_t}=T_t v\wedge w+v\wedge T_t w.
$$
In particular, for $a,a'\in A$, we have
$$
 [a,a']_{\mu_t}=2a\wedge a',\qquad
 [a,b]_{\mu_t}=(1+t)a\wedge b.
$$
Hence, the linear map
$
 J_t:\Lambda^2 V\longrightarrow \Lambda^2 V$ given by 
 $
 v\wedge w\longmapsto[v,w]_{\mu_t}
$
is multiplication by $2$ on $\Lambda^2 A$ and by $1+t$
on $A\wedge b$. 
Thus, it is invertible if and only if $t\ne-1$. 
For $t\ne-1$, note that $\Lambda^2V$ is central in the Lie algebras on both sides, the map  $F_t:\f_{\ell,2}\longrightarrow(W,[\, ,\,]_{\mu_t})$ given by
$
 v+\zeta\longmapsto v+J_t\zeta
$ satisfies 
\[
\begin{aligned}
    [F_t(v+\zeta),F_t(w+\eta)]_{\mu_t}
&=[v+J_t\zeta,w+J_t\eta]_{\mu_t}=[v,w]_{\mu_t} \\
&=J_t(v\wedge w)
=F_t([v+\zeta,w+\eta]).
\end{aligned}
\]
Hence, it is a Lie algebra isomorphism. If $t=-1$, all brackets with $b$ vanish, so $[W, W]_{\mu_{-1}} = \Lambda^2A$ and the Lie algebra is not isomorphic to $\mathfrak{f}_{\ell,2}$. 
\end{proof}

\begin{proposition}\label{prop:Binvariant}
For $t\in\C\setminus\{-1\}$, let $\rho_t$ be an $N$-structure on $X$ associated with $\mu_t$. 
Then for $t,s\in\C\setminus\{-1\}$, $\rho_s\simeq\rho_t $ if and only if $s=t$.
Moreover, $X$ admits infinitely many inequivalent $N$-structures.
\end{proposition}

\begin{proof}
We claim that $t$ is the unique scalar $\lambda$ for which there exists $x\notin[W,W]_{\mu_t}$ satisfying $\mu_t(x, y)=-\lambda\mu_t(y, x)$ for all $y\in W$. 
Taking $x=b$, we have $\mu_t(b, y)=-t\mu_t(y, b) $ for all $y\in W$. 
Conversely, since $[W,W]_{\mu_t}=\Lambda^2 V$, write $x=a+rb+\zeta$, where $a\in A$, $r\in\C$, $\zeta\in \Lambda^2 V$ and $a+rb\ne0$.
Taking $y\in A$ in $\mu_t(x, y)=-\lambda\mu_t(y, x) $, we obtain
$$
 \bigl((1-\lambda)a+(t-\lambda)rb\bigr)\wedge y=0
$$for all $y\in A$.
Since $\dim A\geq2$, it follows that $(1-\lambda)a=0, (t-\lambda)r=0$.
If $r\ne0$, then $\lambda=t$.
Otherwise, $a\ne0$ and $\lambda=1$.
Then, taking $y=b$ in $\mu_t(x, y)=-\lambda\mu_t(y, x)$ gives $a\wedge b=t(a\wedge b)$, and hence $t=1=\lambda$. This proves the claim.

Every isomorphism of pre-Lie algebras preserves the commutator and hence the above characterization of $t$. 
Therefore, $\rho_s\simeq\rho_t $ if and only if $s=t$.
\end{proof}

\begin{proof}[Proof of Theorem \ref{mainthm}]
  It follows directly from Propositions \ref{prop:Ainfinity}, \ref{prop:heisinvariant}, \ref{prop:g2invariant} and \ref{prop:Binvariant}.  
\end{proof}

\end{document}